\documentclass[16pt]{amsart}

\usepackage[utf8]{inputenc}
\usepackage{amsmath,amssymb,amsthm,amsfonts}
\usepackage{hyperref,url}
\usepackage{graphicx}
\usepackage{float}
\usepackage{dsfont}
\usepackage{breqn}
\usepackage{mathtools}
\usepackage{tikz}
\usepackage{mathrsfs}
\usepackage[mathscr]{eucal}
\usepackage[all]{xy}
\usepackage{dsfont}
\usepackage{relsize}
\usepackage{mathtools}
\usepackage{comment}
\usepackage{esint}

\usepackage[top=1.2in, bottom=1.2in, left=1.2in, right=1.2in]{geometry}

\usepackage{enumitem}
\usepackage{color}

\usepackage{lipsum}

\newcommand{\R}{\mathbb{R}}

\newcommand{\Z}{\mathbb{Z}}
\newcommand{\N}{\mathbb{N}}
\newcommand{\may}{>}
\newcommand{\men}{<}

\newtheorem{theorem}{Theorem}[section]
\newtheorem{proposition}[theorem]{Proposition}
\newtheorem{lemma}[theorem]{Lemma}
\newtheorem{corollary}[theorem]{Corollary}

\newtheorem{conjecture}[theorem]{Conjecture}

\theoremstyle{definition}

\newtheorem{remark}[theorem]{Remark}

\newcommand{\commp}[1]{{\color{red} #1}}

\begin{document}

\title{Proper affine isometric actions on Orlicz spaces of hyperbolic groups}

\author{Adrien Boyer}
\address{Adrien Boyer; Université Paris Cité, IMJ-PRG, France.}
\email{adrien.boyer@imj-prg.fr}

\author{Emiliano Sequeira}
\address{Emiliano Sequeira; Centro de Matemática, Universidad de la República, Uruguay.}
\email{esequeira@cmat.edu.uy}

\maketitle

\begin{abstract}
We construct proper affine isometric actions of a non-elementary hyperbolic group on Orlicz spaces, which are determined by Young functions satisfying a certain decay condition. It is done by explicitly defining proper cocycles for right right-regular representation and a boundary representation.
\end{abstract}

\section{Introduction}
The interplay between representation theory and the geometry of affine actions lies at the heart of several fundamental properties of groups. Two important examples are Kazhdan's property (T) and the Haagerup property (also known as a-(T)-menability). Although originally formulated in terms of unitary representations, both properties admit geometric characterizations in terms of affine isometric actions on Hilbert spaces.

Recall that an affine isometric action of a locally compact group $G$ on a Hilbert space $\mathcal{H}$ is of the form
\[
\rho(g)v=\pi(g)v+b(g),
\]
where $\pi$ is a unitary representation of $G$ on $\mathcal{H}$ and $b:G\to\mathcal{H}$ is a continuous $1$-cocycle for $\pi$, that is,
\[
b(gh)=b(g)+\pi(g)b(h)
\]
for every $g,h\in G$. Such an action admits a fixed point if and only if $b$ is a coboundary, namely, if there exists $v_0\in\mathcal{H}$ such that
\[
b(g)=v_0-\pi(g)v_0
\]
for every $g\in G$. On the other hand, the action is proper if and only if
\[
\|b(g)\|_{\mathcal{H}}\longrightarrow+\infty
\qquad\text{as }g\to\infty.
\]

By the Delorme–Guichardet theorem, a locally compact second countable group $G$ has property (T) if and only if every continuous affine isometric action of $G$ on a Hilbert space has a fixed point. Equivalently, the first cohomology group $H^1(G,\pi)$ vanishes for every unitary representation $\pi$ of $G$. In contrast, $G$ has the Haagerup property if and only if it admits a continuous proper affine isometric action on a Hilbert space, or, equivalently, if there exists a unitary representation of $G$ admitting a proper $1$-cocycle.

These geometric characterizations naturally lead to the study of analogous properties beyond the Hilbert space setting. Replacing Hilbert spaces by more general classes of Banach spaces, gives rise to various strengthening of fixed-point properties and weakening of the Haagerup property. In this direction, the study of affine actions on $L^p$-spaces has received considerable attention, revealing a close relationship between the geometry of the underlying Banach space and the rigidity properties of the acting group.

In this work, we focus on the class of Gromov hyperbolic groups. This class provides a particularly interesting framework for the study of affine actions, as it contains both groups with the Haagerup property and groups with Kazhdan's property (T). Although the latter cannot admit proper affine isometric actions on Hilbert spaces, one may ask whether such actions exist upon weakening the isometricity assumption or modifying the geometry of the ambient space.

In this spirit, here is the following conjecture, attributed to Shalom:

\begin{conjecture}[Shalom]
Let $\Gamma$ be a non-elementary hyperbolic group. Then there exists a uniformly bounded linear representation of $\Gamma$ on a Hilbert space admitting a proper cocycle.    
\end{conjecture}

In other words, every hyperbolic group should admit a proper affine action on a Hilbert space whose linear part is uniformly bounded. This conjecture can be viewed as a weakened version of the Haagerup property adapted to the setting of hyperbolic groups.

A different approach consists in retaining the isometricity of the action while replacing the Hilbert space by a suitable Banach space. A celebrated result of Yu establishes that every Gromov hyperbolic group admits a proper affine isometric action on an $\ell^p$-space for all sufficiently large $p$, see \cite{Y}.
Subsequent constructions have revealed a connection between the existence of such actions and the geometry of the Gromov boundary. In particular, Bourdon constructed proper cocycles for finite direct sums of the regular representation on $\ell^p(\Gamma)$ whenever $p$ is strictly larger than the Ahlfors-regular conformal dimension of $\partial\Gamma$. His approach relies on the identification of the first $\ell^p$-cohomology of $\Gamma$ with a Besov space on its boundary. In a different approach, Nica constructed a proper cocycle for the representation induced by  action of $\Gamma$ on the space of geodesics, equipped with a Bowen–Margulis–Sullivan measure, see \cite{N}. Moreover, Tanaka \cite{Tanaka} established the existence of proper affine
isometric actions of hyperbolic groups on certain iterated Orlicz
 spaces, under suitable assumptions on the Young functions.

The purpose of the present work is to extend some of the above constructions to the setting of Orlicz spaces. These spaces provide a natural generalization of $L^p$-spaces, in which the power function $t\mapsto |t|^p$ is replaced by a Young function $\phi$.

From this perspective, the requirement that the exponent $p$ be sufficiently large can be interpreted as a decay condition on the function $t\mapsto |t|^p$ near the origin. This observation motivates the study of proper affine isometric actions on Orlicz spaces associated with Young functions satisfying suitable decay conditions at zero.

More precisely, we establish a sufficient condition on the decay of a doubling Young function $\phi$ which ensures the existence of proper affine isometric actions of a non-elementary hyperbolic group $\Gamma$ on Orlicz spaces associated with $\phi$. We provide two explicit constructions of proper cocycles: the first is based on the right-regular representation and the identification of Orlicz cohomology with Orlicz–Besov spaces on the boundary, while the second relies on the action of the group on the space of geodescis equipped with a Bowen–Margulis–Sullivan measure.

Our results highlight the relationship between the asymptotic behaviour of Young functions and the conformal geometry of the boundary of hyperbolic groups.


\begin{theorem}\label{main}
Let $\Gamma$ be a non-elementary hyperbolic group. Then there exists $Q\may 0$ such that for every doubling Young function $\phi$ satisfying  
\begin{equation}\label{decay}
\sum_{k\in\N} \phi(e^{-k})e^{Qk}\men+\infty,   
\end{equation}
$\Gamma$ admits a proper affine isometric action on an Orlicz space associated to $\phi$.
\end{theorem}

The number $Q$ in Theorem \ref{main} is the dimension of an Ahlfors-regular metric on $\partial\Gamma$, so the decay condition required for $\phi$ is connected to the Ahlfors-regular conformal dimension of $\partial\Gamma$, denoted by $\mathfrak{D}=Cdim_{AR}(\partial\Gamma)$, in the following sense: 
\begin{enumerate}
    \item[(i)] If the Ahlfors-regular conformal dimension is attained, then \eqref{decay} is equivalent to
    $$\sum_{k\in\N} \phi\bigl(e^{-k}\bigr)e^{\mathfrak{D}k}\men+\infty.$$
    \item[(ii)] If the Ahlfors-regular conformal dimension is not attained, then \eqref{decay} is equivalent to
    $$\sum_{k\in\N} \phi\bigl(e^{-k}\bigr)e^{Qk}\men+\infty$$
    for some $Q\may \mathfrak{D}$.
\end{enumerate}
If we take $\phi(t)=\phi^p(t)=|t|^p$, then (i) and (ii) are equivalent to $p\may \mathfrak{D}$. This is the case studied in \cite{B}.

If we take the family of Young functions of the form $\phi(t)=\psi^{p,q}(t)=\frac{|t|^p}{\log(1+|t|^{-1})^q}$ (see \cite{C}), we have the following result:

\begin{corollary}
Assume that the conformal dimension of $\partial\Gamma$ is attained, then $\Gamma$ admits a proper affine isometric action on an Orlicz space associated to $\psi^{p,q}$ for every $(p,q)\geq (\mathfrak{D},1)$ (for the lexicographic order).    
\end{corollary}

This improves the result in the $\ell^p$ case in the sense that we find Young functions between any $\phi^p$ (with $p\may\mathfrak{D}$) and $\phi^{\mathfrak{D}}$ for which the corresponding representation admits a proper cocycle.

Observer that if the Ahlfors-regular conformal dimension is not attained, then $\psi^{\mathfrak{D},q}$ does not satisfy (ii) for any $q$.

The representation constructed in Theorem \ref{main} is induced by the right-regular representation. The proof is an adaptation of an argument given by Bourdon in \cite{B}.

In \cite{N} it is shown that, for a big enough $p\geq 1$, the left diagonal action of $\Gamma$ on $L^p(\partial\Gamma\times\partial\Gamma,m_{BMS})$, where $m_{BMS}$ is the Bowen-Margulis-Sullivan measure, admits a proper cocycle. We give a generalization in terms of Orlicz spaces.

\begin{theorem}\label{main2}
Let $\Gamma$ be a non-elementary hyperbolic group. Then there exists $Q\may 0$ such that, for every doubling Young function $\phi$ satisfying \eqref{decay} for such a $Q$,
$$\sigma(\gamma)f(\xi,\eta)=f(\gamma^{-1}\xi,\gamma^{-1}\eta)$$
defines a linear isometric action of $\Gamma$ on $L^\phi(\partial\Gamma\times\partial\Gamma,m_{BMS})$ admitting a proper cocycle. That is, $\Gamma$ admits a proper affine isometric action whose linear part is $\sigma$.  
\end{theorem}

\subsection*{Acknowledgements:} The first author is deeply grateful to the IRL 2030 IFUMI (Institut Franco-Uruguayen de Mathématiques et Interactions) for its support, without which this work, initiated in the spring of 2025, would not have been possible. The first author also thanks Sophie Grivaux for pointing out a possible connection between boundary representations and Orlicz spaces.
The second author is partially funded by Fondo Vaz Ferreira-DICYT-MEC,
project FVF 2023 522.

\subsection*{Declaration of AI usage:} The appendix was a result of discussions with OpenAI's ChatGPT (GPT-6.1).  Especially Item 3) of Proposition \ref{prop:boundary-quasi-intertwiner}. It has also been used to polish the introduction.  The rest of the work was produced without AI assistance. 

\section{Preliminaries}\label{sec2}

\subsection{Affine actions of groups}

A \textit{linear representation} of a group $\Gamma$ on a vector space $V$ is a group morphism $\pi:\Gamma\to \mathrm{GL}(V)$. If $V$ is a Hilbert space we say that $\pi$ is \textit{unitary} if $\pi(\gamma)$ is a unitary operator for every $\gamma\in\Gamma$, if $V$ is a Banach space we say that $\pi$ is \textit{isometric} if $\pi(\gamma)$ is an isometry for every $\gamma\in\Gamma$. 

A weaker definition can be done in the following way: Let $\mathbb{B}(V)$ be the space of bounded linear operators on a Banach space $V$. We say that a linear representation $\pi:\Gamma\to \mathbb{B}(V)$ is \textit{uniformly bounded} if there exists $C\may 0$ such that $\|\pi(\gamma)\|_{op}\leq C$. Where $\|\ \|_{op}$ denotes the operator norm. 

An \textit{affine action} of $\Gamma$ on $V$ is a group morphism $\rho:\Gamma\to \mathrm{Aff}(V)$, where $\mathrm{Aff}(V)$ is the space of invertible affine transformations of $V$. That is, we can write
\begin{equation}\label{Afin}
\rho(\gamma)v=\pi(\gamma)v+b(\gamma),
\end{equation}
where $\pi:\Gamma\to \mathrm{GL}(V)$ is a linear representation and $b$ is a function from $\gamma$ to $V$. Observe that the equality $\rho(\gamma_1\gamma_2)=\rho(\gamma_1)\circ\rho(\gamma_2)$ implies
\begin{equation}\label{cocycle}
b(\gamma_1\gamma_2)=\pi(\gamma_1)b(\gamma_2)+b(\gamma_1)\end{equation}
for all $\gamma_1,\gamma_2\in\Gamma$. The equality \eqref{cocycle} is known as \textit{cocycle condition} and $b$ is say to be a \textit{cocycle} for the linear representation $\pi$.
The existence of such a cocycle is equivalent to the existence of an affine action whose linear part is $\pi$. The space of cocycles for the linear representation $\pi$ is denoted by $\mathcal{Z}(\Gamma,\pi)$.

We say that $v_0\in V$ is a fixed point for $\rho$ if $\rho(\gamma)v_0=v_0$ for every $\gamma\in\Gamma$. Observe that this is equivalent to 
\begin{equation}\label{cobord}
b(\gamma)=v_0-\pi(\gamma)v_0   
\end{equation}
for every $\gamma\in\Gamma$. In this case we say that $b$ is a \textit{cobord} for the linear representation $\pi$. We denote by $\mathcal{B}(\Gamma,\pi)$
 the space of cobords for $\pi$ and define the first space of \textit{group cohomology} of the pair $(\Gamma,\pi)$ as
$$H^1(\Gamma,\pi)=\frac{\mathcal{Z}(\Gamma,\pi)}{\mathcal{B}(\Gamma,\pi)}.$$
Observe that this cohomology space is not trivial if and only if there exists an affine action of $\Gamma$ without fixed point whose linear part is $\pi$.

We are interested in the case when $V$ is a Banach space and $\Gamma$ is a locally compact topological group (in particular, when $\Gamma$ is finitely generated) and $\pi$ is an isometric representation. In this case we say that an affine action $\rho$ as in \eqref{Afin} is \textit{proper} if  $\|b(\gamma_n)\|\to +\infty$ when $\gamma_n\to\infty$ (that is, for every compact set $K\subset \Gamma$ there exists $n_0\in\mathbb{N}$ such that $\gamma_n\notin K$ for every $n\geq n_0$). Observe that, if $v_0\in V$ is fixed by $\rho$, then
$$\|b(\gamma)-v_0\|=\|\rho(\gamma)0-\rho(\gamma)v_0\|=\|v_0\|$$
for every $\gamma\in\Gamma$, which implies that, if $b$ is a proper cocycle, then $\rho$ does not have fixed point and, as a consequence, $b$ cannot be a cobord. Therefore, the existence of a proper cocycle implies the non-vanishing of the first space of group cohomology.
The converse is not always true.

\subsection{Geometric Framework}

We provide a brief overview of the geometric setting and relevant regularity assumptions. For a detailed exposition, see \cite{BH}.

Consider $X$ a metric space, where the distance between two points $x,y\in X$ is denoted by $|x-x'|$. The \textit{Gromov product centered at $w\in X$} is defined by 
$$(\cdot|\cdot)_w:X\times X\to\R,\ (x|y)_w=\frac{1}{2}\Bigl(|x-w|+|y-w|-|x-y|\Bigr).$$
We say that $X$ is \emph{hyperbolic} if there exists \(\delta \geq 0\) such that for all $x,y,z,w$ one has
\begin{equation}\label{Gprod}
   (x|y)_w\geq \min\bigl\{(x|z)_w,(y|z)_w\bigr\}-\delta. 
\end{equation}
We also say that $X$ is \textit{$\delta$-hyperbolic}.
In this work, we restrict attention to \emph{proper} hyperbolic metric spaces, where every closed ball is compact.


A sequence \((x_n)\) in \(X\) is said to \emph{converge at inifity} if \((x_i|x_j)_w \to +\infty\) as \(i, j \to +\infty\). An equivalence relation is defined by
\[
(x_n) \sim (y_n) \iff (x_i| y_j)_w \to +\infty \quad \text{as } i, j \to +\infty.
\]
Observe that
$$\Bigl|(x|y)_w-(x|y)_z\Bigr|\leq |x-y|$$
for all $x,y,z,w$, then the convergence at infinity and the equivalence relation does not depend on the center $w$.

The equivalence classes form the \emph{Gromov boundary} of \(X\), denoted by \(\partial X\), which is independent of the basepoint \(w\). The topology on \(X\) extends naturally to the \emph{bordification} \(\overline{X} := X \cup \partial X\), where both \(\overline{X}\) and \(\partial X\) are compact.

The Gromov product can be extended to \(\overline{X} \times \overline{X}\) by:
\begin{equation}\label{gromovextended}
(\xi|\eta)_w := \sup \liminf_{i, j} (x_i|y_j)_w,
\end{equation}
where the supremum is over all sequences \((x_n)\) and \((y_n)\) representing \(\xi\) and \(\eta\), respectively. This extension, however, is generally not continuous.

For $\epsilon\may 0$ small enough, the boundary \(\partial X\) can be equipped with a family of \emph{visual metrics}, denoted \(\bigl(d_{w, \epsilon}\bigr)_{w\in X}\), such that 
$$d_{w,\epsilon}(\xi,\eta)\asymp e^{-\epsilon (\xi|\eta)_w}.\footnote{We write $f\asymp g$ if there exits $C\geq 1$ such that $C^{-1}f\leq g\leq Cf$.}$$
They are all in the same Lipschitz class and generate the topology of $\partial X$.

The open ball of radius \(r\) centered at \(\xi\in \partial X\) for $d_{w,\epsilon}$ is denoted $B_{w,\epsilon}(\xi,r)$.

The Gromov product's lack of continuity on the bordification is well-documented (e.g., \cite[Example 3.16]{BH}). Following \cite{NS}, a hyperbolic space \(X\) is called \(\epsilon\)-\emph{good} (\(\epsilon > 0\)) if, for any \(w \in X\): 
\smallskip

\begin{itemize}
    \item The Gromov product \((\cdot|\cdot)_w\) extends continuously to \(X \cup \partial X\).
    \item The map \(d_{w, \epsilon}: (\xi, \eta) \mapsto e^{-\epsilon (\xi,|\eta)_w}\) defines a metric on \(\partial X\).
\end{itemize}
\smallskip

While classical \(\delta\)-hyperbolic theory assumes geodesicity, ensuring the continuous extension of the Gromov product to the boundary requires working with \emph{roughly geodesic} spaces. A \emph{rough geodesic} \(r: [a, b] \to X\) joining \(x=r(a)\) and \(y=r(b)\) satisfies
\begin{equation}\label{roughgeo}
|t - s| - C_X \leq |r(t)-r(s)| \leq |t - s| + C_X,
\end{equation}
for all \(t, s \in [a, b]\), where \(C_X > 0\).

\smallskip

A \textit{quasi-isometry} is a function between metric spaces $F:X\to Y$ satisfying:
\begin{enumerate}
    \item[(i)] There exist constants $\lambda\geq 1$ and $\epsilon\geq 0$ such that 
    $$\lambda^{-1}|x-x'|-\epsilon\leq |F(x)-F(x')|\leq \lambda |x-x'|+\epsilon$$
    for all $x,x'\in X$.
    \item[(ii)] There exists $C\geq 0$ such that for every $y\in Y$ there exists $x\in X$ with $|F(x)-y|\leq C$.
\end{enumerate}
Hyperbolicity is a quasi-isometry invariant for roughly geodesic spaces (see \cite{BS}).

\smallskip

A homeomporhism $f:(Z_1,d)\to (Z_2,d')$ is a \textit{quasi-symmetry} if there exists an increasing homeomporphism $\varphi:(0,+\infty)\to (0,+\infty)$ such that for all $z_1,z_2,z_3\in Z_1$ we have
$$\frac{d'\bigl(f(z_1),f(z_2)\bigr)}{d'\bigl(f(z_1),f(z_3)\bigr)}\leq \varphi\left(\frac{d\bigl(z_1,z_2\bigr)}{d\bigl(z_1,z_3\bigr)}\right).$$
Two distances $d$ and $d'$ on $Z$ are \textit{quasi-symmetrically equivalent} if $Id:(Z,d)\to (Z,d')$ is a quasi-symmetry. A \textit{conformal gauge} on $Z$ is a maximal class of distances that are mutually quasi-symmetrically equivalent. 

If $X$ is a roughly geodesic proper hyperbolic spaces, then two visual metrics on $\partial X$ are quasi-symmetrically equivalent, that is, they are in the same conformal gauge (see \cite{BS}). We will call it \textit{the visual conformal gauge} of $\partial X$. Moreover, if two such hyperbolic spaces $X$ and $Y$ are quasi-isometric, then their boundaries are quasi-symmetric (considering any pair of visual metrics on their boundaries). Indeed, a quasi-isometry $F:X\to Y$ induces a quasi-symmetry 
$\partial F:\partial X\to\partial Y$, where if $\xi\in\partial X$ is represented by the sequence $(x_n)$, then $\partial F(\xi)$ is the class of $(F(x_n))$.

An important quasi-symmetry invariant is the \textit{Ahlfors-regular conformal dimension}, introduced in \cite{BP}. We say that a metric space $(Z,d)$ is \textit{$Q$-Ahlfors-regular} if there exists a Borel measure $\mu$ on $Z$ and $C\geq 1$ such that 
\begin{equation}\label{AR}
 C^{-1}r^Q\leq \mu\bigl(B(z,r)\bigr)\leq Cr^Q   
\end{equation}
for every $z\in Z$ and $0\men r\leq \mathrm{diam}(Z)$. The existence of such a measure $\mu$ implies that \eqref{AR} is also satisfied by the $Q$-dimensional Hausdorff measure \cite[Section 8.7]{H}. Now, if $J$ is a conformal gauge on $Z$ we consider its \textit{Ahlfors-regular conformal dimension}, denoted by $Cdim_{AR}(J)$, as the infinum of $Q\geq 0$ such that there exits a $Q$-Ahlfors-regular metric in $J$. If $J$ is the visual conformal gauge of $\partial X$ we also write $Cdim_{AR}(\partial X)$. In this context the Ahlfors-regular conformal dimension becomes also a quasi-isometry invariant.

If ther exists $d\in J$ whose Hausdorff dimension is $Cdim_{AR}(J)$, we say that the Ahlfors-regular conformal dimension \textit{is attained}.



\smallskip

In the context of $\epsilon$-good spaces, the Busemann function is defined as :
\begin{equation}\label{buseman}
\beta_{\cdot}(\cdot,\cdot):(\xi,x,y)\in \partial X \times X \times X \mapsto \beta_{\xi}(x,y)= \lim_{z\to \xi}|x-z|-|z-y|\in \mathbb{R}.
\end{equation}

Notice that
$$|x-z|-|z-y|=(z|y)_x-|x-y|,$$
then the continuity of the Gromov product assures that the above limit exists and
\begin{equation}\label{buseman}
 \beta_{\xi}(x,y)= 2(\xi|y)_{x}-|x-y|.
\end{equation}
From the definition we obtain the following equalities:
\begin{equation}\label{propBusemann1}
\beta_\xi(x,z)=\beta_\xi(x,y)+\beta_\xi(y,z)\quad \text{for all }x,y,z\in X,\ \xi\in\partial X.  
\end{equation}
\begin{equation}\label{propBusemann2}
\beta_{\varphi\xi}(\varphi (x),\varphi(y))=\beta_\xi(x,y)\quad\text{for all }x,y\in X,\ \xi\in\partial X,\ \varphi\in\mathrm{Isom}(X).    
\end{equation}



Observe that the family of visual metrics $d_{w,\epsilon}(\cdot,\cdot)=e^{-\epsilon(\cdot|\cdot)_w}$ satisfies the following conformal relation:
\begin{equation}\label{visualrough}
d_{y,\epsilon}(\xi,\eta)= e^ {\frac{\epsilon}{2} (\beta_{\xi}(x,y)+\beta_{\eta}(x,y))}d_{x,\epsilon}(\xi,\eta)
\end{equation} 
for all $x,y\in X$ and $\xi,\eta \in \partial X$.

\smallskip

Let $\Gamma \to \mbox{Iso}(X,d)$ be a proper discontinuous and cocompact action of a non-elementary discrete group on a proper roughly-geodesic hyperbolic space and consider on $\partial X$ the family of visual metrics $(d_{x,\epsilon})_{x\in X}$. Observe that $\Gamma$ acts by quasi-symmetries on $\partial X$.

A \textit{$Q$-quasi-conformal density} on $\partial X$ for the action of $\Gamma$ is a family of Radon positive and finite measures $\nu=(\nu_x)_{x \in X}$ that are mutually absolutely continuous such that $\nu_{\gamma x}=\gamma_*\nu_x$, which means
$$\nu_{\gamma x}(A)=\nu_x\bigl(\gamma^{-1}A\bigr)$$
for every Borel set $A\subset\partial X$, and
\begin{equation}\label{qsDensity}
\frac{d\nu_{y}}{d\nu_{x}}(\xi)\asymp e^{\epsilon Q \beta_{\xi}(x,y)}.    
\end{equation} 
The existence of such a family with dimension $Q=e(\Gamma)/\epsilon$, where 
\begin{equation}\label{volumegrowth}
    e(\Gamma) := \limsup_{R \to \infty} \frac{1}{R} \log |\Gamma \cdot x \cap B(x, R)|,
\end{equation}
is proved in \cite{BHP}.   

If $X$ is $\epsilon$-good $\nu$ can be taken so that \eqref{qsDensity} is a equality. In this case we say that $\nu$ is a \textit{$Q$-conformal density}. Moreover, we have 
$$\nu_x\left(B_{x,\epsilon}(\xi,r)\right)\asymp r^Q$$
for every $x\in X$, $\xi\in \partial X$ and $0\men r\leq \mathrm{diam}(\partial X,d_{x,\epsilon})$, that is, $(\partial X,d_{x,\epsilon})$ is $Q$-Ahlfors-regular for every $x\in X$ (\cite{Co}). 
For quasi-conformal measures and their dimension with respect
to a visual metric, see \cite[Section~3.2]{Gar}.



\subsection{Finitely generated groups}

Given a finitely generated group $\Gamma$ with $S\subset \Gamma$ a finite symmetric generator, we consider the \textit{Cayley graph} of the pair $(\Gamma,S)$, denoted by $X_{\Gamma,S}=\mathrm{Cay}(\Gamma,S)$, where the vertices are the elements of $\Gamma$ and two of them $\gamma_1$ and $\gamma_2$ are adjacent if there exists $s\in S$ such that $\gamma_1=\gamma_2s$. We can consider in $X_{\Gamma,S}$ the length distance $d_S$ making every edge isometric to the interval $[0,1]$. The restriction of this distance to $\Gamma\subset X$ is known as the \textit{word metric} associated to $S$ and is denoted by $d_S$. Observe that $\Gamma$ acts by isometries by left-translations on $(\Gamma,d_S)$ and  $(X_{\Gamma,S},d_S)$. 

We have that, if $S$ and $S'$ are two symmetric finite generators of $\Gamma$, then $(X_{\Gamma,S},d_S)$, $(X_{\Gamma,S'},d_{S'})$, $(\Gamma,d_S)$ and $(\Gamma,d_{S'})$ are all in the same quasi-isometry class. In particular, the visual conformal gauge of a hyperbolic group $\Gamma$ or some Cayley graph does not depend on the chosen finite generator.

Observe that $(X_{\Gamma,S},d_S)$ is geodesic and proper, while $(\Gamma,d_S)$ is roughly geodesic and proper. We say that $\Gamma$ is a \textit{hyperbolic group} if $(\Gamma,d_S)$ (or, equivalently, $X_{\Gamma,S}$) is hyperbolic for any generator $S$. 

The space $(\Gamma,d_S)$ is not $\epsilon$-good in general; however, $d_S$ is quasi-isometrically equivalent to an $\epsilon$-good hyperbolic metric. See for example the construction of the Green metric in \cite{BB,BHP}. In particular, under an exponential growth hypothesis, the Green metric in $\Gamma$ is left-invariant.

\subsection{Young functions and Orlicz spaces}

A \textit{young function} is an even convex function $\phi:\R\to[0,+\infty)$ such that $\phi(t)=0$ if and only if $t=0$.

Given a measurable function $f$ in a measure space $(Z,\mu)$, we write
$$\varrho_\phi(f)=\int_Z \phi(f)\, d\mu.$$
The $L^\phi$-norm (or Luxemburg norm associated to $\phi$) of $f$ is
$$\|f\|_\phi=\inf\bigl\{\alpha>0 : \varrho_\phi(f/\alpha)\leq 1\bigr\}.$$
The \textit{Orlicz space} $L^\phi(Z)=L^\phi(Z,\mu)$ is defined as the space of (a.e.) classes of functions $f:Z\to\R$ with $\|f\|_\phi\men+\infty$. This is a Banach space with the norm $\|\ \|_\phi$ (see \cite{RR}). If $\mu$ is the counting measure we write $L^\phi(Z)=\ell^\phi(Z)$.

We say that $\phi$ is \textit{doubling} if there exists $D>1$ such that for every $t\geq 0$,
$$\phi(2t)\leq D\phi(t).$$
This condition has favorable implications for the $L^\phi$-norm and the corresponding Orlicz spaces.

\begin{lemma}[Lemma 2.2 in \cite{C}]\label{lemaMati}
Let $\phi$ be a doubling Young function with constant $D$. Then for every $t\in[0,1]$ and $s\geq 0$, we have
$$t^D\phi(s)\leq \phi(ts).$$
\end{lemma}

\begin{lemma}\label{lemmaDoub2}
If $\phi$ is a doubling Young function, there exists a homeomorphism $\theta:[0,+\infty)\to [0,+\infty)$ such that
$$\phi(ts)\leq \theta(t)\phi(s)$$
for all $t,s\geq 0$.
\end{lemma}

\begin{proof}
If $t<1$, by convexity we have
    $$\phi(ts)\leq \phi(ts+(1-t)0)\leq t\phi(s).$$

If $t\geq 1$, by the previous lemma we have
    $$\frac{1}{t^D}\phi(ts)\leq \phi\left(\frac{1}{t}ts\right)=\phi(s).$$

Finally, we define 
$$\theta(t)=\left\{\begin{array}{cc}
    t & \text{if }t<1 \\
    t^D & \text{if }t\geq 1
\end{array}\right.$$
\end{proof}

\begin{lemma}\label{lemaDoubling}
Let $\phi$ be a doubling Young function. Then
\begin{enumerate}
    \item[(i)] $\|f\|_\phi<+\infty$ if and only if $\varrho_\phi(f)<+\infty$.
    \item[(ii)] $\|f_n-f\|_\phi\to 0$ if and only if $\varrho_\phi(f_n-f)\to 0$.
    \item[(iii)] $\|f_n\|_\phi\to +\infty$ if and only if $\varrho_\phi(f_n)\to +\infty$.
\end{enumerate}
\end{lemma}

\begin{proof} Let $\theta$ as above and prove $(i)$.

On the one hand, if $\varrho_\phi(f)\men+\infty$, then $f/\alpha\to 0$ a.e. when $\alpha\to+\infty$. Thus, the Dominated Convergence Theorem implies that there exists $\alpha\may 0$ such that $\varrho_\phi(f/\alpha)\men 1$ and then $\|f\|_\phi\men+\infty$. 

On the other hand, if $\|f\|_\phi\men +\infty$, then
\begin{equation}\label{(uno)}
\varrho_\phi(f)=\int_Z \phi\left(\frac{2\|f\|_\phi f}{2\|f\|_\phi}\right) d\mu\leq \theta\bigl(2\|f\|_\phi\bigr)\int_Z \phi\left(\frac{f}{2\|f\|_\phi}\right) d\mu\leq \theta\bigl(2\|f\|_\phi\bigr)\men+\infty.
\end{equation}

Items $(ii)$ and $(iii)$ are derived from $(i)$, \eqref{(uno)} and the following: If $\|f\|_\phi\leq 1$, then by Lemma \ref{lemaMati} we have
$$\varrho_\phi(f)=\int_Z \phi\left(\frac{\|f\|_\phi/2 f}{\|f\|_\phi/2}\right) d\mu\geq \left(\frac{\|f\|_\phi}{2}\right)^D\int_Z \phi\left(\frac{f}{\|f\|_\phi/2}\right) d\mu\geq \left(\frac{\|f\|_\phi}{2}\right)^D.$$
If $\|f\|_\phi>1$, then for every $\alpha\in \bigl(1,\|f\|_\phi\bigr)$ we have
$$1\leq \varrho_\phi(f/\alpha)\leq \frac{1}{\alpha}\varrho_\phi(f),$$
which implies
$\|f\|_\phi\leq 2\varrho_\phi(f).$
\end{proof}

Let us give some examples of families of Young functions. The most common is $\phi^p(t)=|t|^p$ for $p\geq 1$. In this case we have $L^{\phi^{p}}(Z,\mu)=L^{p}(Z,\mu)$ for any measure space $(Z,\mu)$.

The above family is contained in the following  families:
\begin{align*}
\phi^{p,q}(t) &=|t|^p\log(1+|t|)^q,\\
\psi^{p,q}(t)&=\frac{|t|^p}{\log(1+|t|^{-1})^q}.
\end{align*}
for $p\geq 1$ and $q\geq 0$. 

\begin{lemma}
For $p\geq 1$ and $q\geq 0$ the functions $\phi^{p,q}$ and $\psi^{p,q}$ are doubling Young functions.    
\end{lemma}

\begin{proof}
The convexity can be verified by studying the second derivative of the functions $\phi^{p,q}$ and $\psi^{p,q}$ on $(0,+\infty)$. Let us prove the doubling condition. 

On the one hand, for $t\geq 0$,
$$\frac{\phi^{p,q}(2t)}{\phi^{p,q}(t)}=\frac{(2t)^p\log(1+2t)^q}{t^p\log(1+t)^q}\leq \frac{2^pt^p\log((1+t)^2)^q}{t^p\log(1+t)^q}\leq 2^{p+q}.$$
On the other hand,
\begin{align*}
\frac{\psi^{p,q}(2t)}{\psi^{p,q}(t)} &=\frac{(2t)^p}{\log(1+t^{-1}/2)^q}\frac{\log(1+t^{-1})^q}{t^p}\\
&\leq 2^p \frac{\log\bigl((1+t^{-1}/2)^2\bigr)^q}{\log(1+t^{-1}/2)^q}=2^{p+q}.
\end{align*}

\end{proof}

Observe that, when $t\to 0$ we have $\phi^{p,q}(t)\sim t^{p+q}$, then in the discrete case $\|\ \|_{\phi^{p,q}}$ is equivalent to $\|\ \|_{p+q}$ and $\ell^{\phi^{p,q}}(Z)$ coincides with $\ell^{p+q}(Z)$. This means that this family does not offer anything new compared to the classic $L^p$-norm in the discrete case. However, $\phi^{p,q}(t)$ is not equivalent to $\phi^r(t)$ when $t\to+\infty$ for any $r\geq 1$ if $q\neq 0$, so the corresponding spaces present differences in the non-discrete case. 

The opposite occurs for $\psi^{p,q}$. Indeed, it beheves as $\phi^{p+q}$ at $+\infty$ but it is not comparable with $\phi^r$ at $0$ for any $r\geq 0$. This makes this second family more interesting for the discrete case.

For more details on Orlicz spaces see \cite{RR}.

\section{The right-regular representation, Orlicz cohomology and Orlicz-Besov spaces}

Assume that $\Gamma$ is a finitely generated group equipped with a length metric $d_s$ for $S\subset\Gamma$ a symmetric finite generator. Given a doubling Young function $\phi$ we consider the right-regular representation  $$\mathfrak{r}_\phi:\Gamma\to\mathrm{Isom}\bigl(\ell^\phi(\Gamma)\bigr),\quad
\mathfrak{r}_\phi(\gamma)f(x)=f(x\gamma).$$
We can equip the space of cocycles $\mathcal{Z}(\Gamma,\mathfrak{r}_{\phi})$ with the norm
$$\|c\|_S=\max_{s\in S} \|c(s)\|_\phi,$$
which is complete and induces the compact-open topology (see \cite[Proposition 6.4]{KS}). Recall that the first space of group cohomology of the pair $(\Gamma,\mathfrak{r}_\phi)$ is 
$$H^1\bigl(\Gamma,\mathfrak{r}_\phi\bigr)=\frac{\mathcal{Z}(\Gamma,\mathfrak{r}_{\phi})}{\mathcal{B}(\Gamma,\mathfrak{r}_{\phi})}.$$
We can also consider the corresponding reduced cohomology space
$$\overline{H}^1\bigl(\Gamma,\mathfrak{r}_\phi\bigr)=\frac{\mathcal{Z}(\Gamma,\mathfrak{r}_{\phi})}{\overline{\mathcal{B}(\Gamma,\mathfrak{r}_{\phi})}\bigr)},$$
which has the advantage of being a Banach space with the inherited norm.

In \cite{KS} it is shown that these cohomology spaces are invariant by quasi-isometries and that are respectively isomorphic (as topological vector spaces) to the first space of simplicial $\ell^\phi$-cohomology and the first space of reduced simplicial $\ell^\phi$-cohomology of a Cayley graph of $\Gamma$. 

The \textit{first space of simplicial $\ell^\phi$}-cohomology of $X=X_{\Gamma,S}$ can be seen as
$$\ell^\phi H^1(X)=\frac{\left\{f:\Gamma\to\R : \|\mathfrak{d} f\|_\phi\men+\infty\right\}}{\ell^\phi(\Gamma)+\R},$$
where $\R$ denotes the space of constants functions and $\mathfrak{d}$ is the cobord operator, defined by $\mathfrak{d} f(\gamma_1,\gamma_2)=f(\gamma_2)-f(\gamma_1)$. 

If $\Gamma$ (and then $X$) is hyperbolic, then $\ell^\phi H^1(X)$ isomorphic to the Orlicz-Besov space

\begin{align}\label{Besovspace}
B_\phi(\partial \Gamma,d)=\{u:\partial \Gamma\to\R:\|u\|_{B_\phi}\men+\infty\}/\R,
\end{align}
where
$$\|u\|_{B_\phi}=\inf\left\{\alpha\may 0: \int_{\partial \Gamma\times\partial \Gamma}\phi\left(\frac{|u(\xi)-u(\eta)|}{\alpha}\right)\,\frac{d\mu(\xi)d\mu(\eta)}{d(\xi,\eta)^{2Q}}\leq 1\right\}.$$
Here $d$ denotes a $Q$-Ahlfors-regular distance in the visual conformal gauge of $\partial \Gamma$ and $\mu$ is the corresponding Hausdorff measure (the existence of such a metric is given by the existence of quasi-conformal densities). The identification is given via the radial limit
$$f\mapsto f_\infty,\ f_\infty(\xi)=\lim_{n\to+\infty} f(r_\xi(n)),$$ 
defined in \cite{BP}, where $r_\xi$ is a geodesic ray in $X$ from $1\in\Gamma$ to $\xi\in\partial\Gamma=\partial X$. The inverse identification is given by
\begin{equation}\label{efeu}
   u\mapsto f_u,\ f_u(\gamma)=\fint_{\mathcal{O}(\gamma)}u(\xi)\,d\mu(\xi)=\frac{1}{\mu\bigl(\mathcal{O}(\gamma)\bigr)}\int_{\mathcal{O}(\gamma)}u(\xi)\,d\mu(\xi), 
\end{equation}
where the \textit{shadow} $\mathcal{O}(\gamma)$ is the set of limit points of geodesic rays on $X_{\Gamma,S}$ from $1\in\Gamma$ that intersect the ball $B(\gamma,R)$ with $R\may 0$ fixed. See \cite{C}.

As a consequence, if $\Gamma$ is hyperbolic, $H^1\bigl(\Gamma,\mathfrak{r}_{\phi}\bigr)$ is isomorphic to $B_p(\partial\Gamma,d)$. Since the second one is a Banach space, then we have $H^1\bigr(\Gamma,\mathfrak{r}_{\phi}\bigr)=\overline{H}^1\bigr(\Gamma,\mathfrak{r}_{\phi}\bigr)$. In addition,  $B_\phi(\partial \Gamma,d)$ and $B_\phi(\partial \Gamma,d')$ are isomorphic for any pair of Ahlfors-regular distances $d$ and $d'$ in the visual conformal gauge of $\partial\Gamma$.

\begin{remark}\label{rmkSombras}
It is easy to see that for every sequence $(\gamma_n)\subset\Gamma$ going to infinity (that is, $d_S(\gamma_n,1)\to +\infty$), then $\mathrm{diam}(\mathcal{O}(\gamma))\to 0$. Since the balls in $\Gamma$ are finite we have that for every $s\may 0$ there exists $r_0\may 0$ such that for every $r\geq r_0$ we have $\mathrm{diam}(\mathcal{O}(\gamma))\men s$ if $d_s(\gamma,1)\may r$.

If $d$ is a visual metric of parameter $\epsilon\may 0$ (that is, $d(\xi,\eta)\asymp e^{-\epsilon(\xi|\eta)}$), then a better estimation of the diameter of $\mathcal{O}(\gamma)$ can be obtain in terms of $d(\gamma,1)$ by comparing this distance with $(\xi|\eta)_1$ for $\xi,\eta\in \mathcal{O}(\gamma)$.
\end{remark}

It is known that $B_p(\partial\Gamma,d)$ (that is, $B_\phi(\partial\Gamma,d)$ for $\phi(t)=|t|^p$ for every $t\in\R$) contains all Lipschitz funcion on $\partial\Gamma$ if $p$ is bigger than the Ahlfors-regular conformal dimension of $\partial \Gamma$. For the Orlicz case, a similar argument shows that a certain decay condition at $0$ on $\phi$ assure the same result. 

\begin{proposition}\label{propBesov}
Let $d$ a $Q$-Ahlfors-regular metric in the visual conformal gauge of $\partial\Gamma$ and $\phi$ a Young function. If $\phi$ is a doubling Young function satisfying \eqref{decay} then $B_\phi(\partial\Gamma,d)$ contains all Lipschitz functions on $\partial\Gamma$.
\end{proposition}

\begin{proof} Let $u:\partial\Gamma\to\R$ be a $L$-Lipschitz function, denote $A_k(\xi)=B(\xi,e^{-k})\setminus \overline{B(\xi,e^{-k-1})}\subset\partial\Gamma$ and take $k_0\in\Z$ is such that $\mathrm{diam}\, \partial\Gamma\leq e^{-k_0-1}$. Then
\begin{align*}
\int_{\partial\Gamma\times\partial\Gamma}\frac{\phi\bigl(|u(\xi)-u(\eta)|\bigr)}{d(\xi,\eta)^{2Q}}\,d\mu(\xi)d\mu(\eta)&=\int_{\partial\Gamma}\left(\sum_{k= k_0}\int_{A_k(\xi)}\frac{\phi\bigl(|u(\xi)-u(\eta)|\bigr)}{d(\xi,\eta)^{2Q}}\,d\mu(\xi)\right)d\mu(\eta)\\
&\leq \int_{\partial\Gamma}\left(\sum_{k= k_0}\int_{A_k(\xi)}\frac{\phi\bigl(Le^{-k}\bigr)}{e^{-2Q(k+1)}}\,d\mu(\xi)\right)d\mu(\eta)\\
&\leq \int_{\partial\Gamma}\left(\sum_{k= k_0}C\frac{\phi\bigl(Le^{-k}\bigr)}{e^{-Q(k+1)}}\right)d\mu(\eta)\\
&=Ce^{Q}\mu(\partial\Gamma)\theta(L) \sum_{k\in\N}\frac{\phi(e^{-k})}{e^{-Qk}}\men +\infty.
\end{align*}
In the second line we use that $f$ is $L$-Lipschitz, in the third line we use that $\mu$ is $Q$-Ahlfors-regular and in the forth line that $\phi$ is doubling. Here $\theta$ is as in Lemma \ref{lemmaDoub2}.

\end{proof}

Observer that condition \eqref{decay} gives the non-vanishing of $B_p(\partial \Gamma,d)$ (and as a consequence of $H^1\bigl(\Gamma,\mathfrak{r}_{\phi}\bigr)$) because if $\xi_0$ is a fixed point in $\partial\Gamma$, then $\xi\mapsto d(\xi,\xi_0)$ is a Lipschitz function.

If $\phi$ is doubling, the above proposition implies that, if $\phi$ satisfies \eqref{decay}, then there exists a cocycle in $\mathcal{Z}\bigl(\Gamma,\mathfrak{r}_{\phi}\bigr)$ that is not a cobord. 
Moreover, it allows to give a proof of Theorem \ref{main} following the argument given for the $\ell^p$-case in \cite{B}.


\begin{proof}[Proof of Theorem \ref{main}]
Let us say that two points $\xi,\eta\in\partial\Gamma$ are \textit{$C$-diametrically opposed} if there is a geodesic $(\xi,\eta)$ in $X$ intersecting a ball $B(1,C)\subset X$. 

Observe that, since $\partial\Gamma$ is compact, we can choose Lipschitz functions $u_1,\ldots,u_k:\partial\Gamma\to\R$ such that, if $\xi,\eta\in\partial\Gamma$ are $C$-diametrically opposed (for $C$ to be determined), then $|u_i(\xi)-u_i(\eta)|\geq 1$ for some $i=1,\ldots,k$ (for example, we can take functions of the form $\xi\mapsto \lambda d(\xi,\xi_0)$ for fixed $\xi_0\in \partial\Gamma$ and $\lambda\may 1$). By Proposition \ref{propBesov} these functions belong to $B_\phi(\partial \Gamma,d)$, then we can take $f_{u_1},\ldots,f_{u_k}:\Gamma\to \R$, defined as in \eqref{efeu}, that are not trivial in the $\ell^\phi$-cohomology (that is, they do not belong to $\ell^\phi(\Gamma)+\R$).

Define, for each $i=1,\ldots,k$, the cocycle
$$c_i:\Gamma\to\ell^\phi(\Gamma), c_i(\gamma)=\pi(\Gamma) f_{u_i}-f_{u_i}.$$
Let us see that $c_i$ is well defined, that is, $c_i(\gamma)\in\ell^\phi(\Gamma)$ for every $\gamma\in\Gamma$. For that let $\gamma=s_1\cdots s_m$ with $s_1,\ldots,s_m\in S$ and write $\gamma_j=s_1\cdots s_{j-1}$, then
\begin{align*}
\varrho_\phi\bigl(c_i(\gamma)\bigr) &=\sum_{x\in\Gamma} \phi\bigl(f_{u_i}(x\gamma)-f_{u_i}(x)\bigr)\\
&=\sum_{x\in\Gamma} \phi\left(\sum_{j=1}^{m} f_{u_i}(x\gamma_js_j)-f_{u_i}(x\gamma_j)\right)\\
&\leq\frac{\theta(m)}{m} \sum_{j=1}^m \sum_{x\in \Gamma} \phi\Bigl(f_{u_i}(x\gamma_js_j)-f_{u_i}(x\gamma_j)\Bigr)\\
&\leq \theta(m)\varrho_\phi(\mathfrak{d} f_{u_i})\men+\infty.
\end{align*}
By Lemma \ref{lemaDoubling} This implies $\|c_i(\gamma)\|_\phi\men+\infty$.

Observe that, since $f_i\notin \ell^\phi(\Gamma)+\R$, then $c_i$ is not a cobord. 

Now we consider the representation
$$\mathfrak{R}:\Gamma\to Isom\Bigl(\ell^\phi(\Gamma\times\{1,\ldots,k\})\Bigr),\  \mathfrak{R}(\gamma)f(x,i)=f(x\gamma,i)$$
and the cocycle
$$c:\Gamma\to \ell^\phi(\Gamma\times\{1,\ldots,k\}),\ c(\gamma)(x,i)=c_i(\gamma)(x).$$
Let us see that $c$ is proper: write $\gamma_0=1,\ldots,\gamma_\ell=\gamma$ the vertices of a geodesic segment in $X$, then
\begin{align*}
\varrho_\phi(c(\gamma)) &=\sum_{i=1}^k\sum_{x\in\Gamma}\phi\bigl(c(\gamma)(x,i)\bigr)=\sum_{i=1}^k\sum_{x\in\Gamma}\phi\bigl(f_{u_i}(x\gamma)-f_{u_i}(x)\bigr)\geq \sum_{i=1}^k\sum_{n=1}^\ell \phi\bigl(f_{u_i}(\gamma_n^{-1}\gamma)-f_{u_i}(\gamma_n^{-1})\bigr)\\
&= \sum_{i=1}^k\sum_{n=1}^\ell \phi\left(\fint_{\mathcal{O}(\gamma_n^{-1}\gamma)}u_i(\xi)\,d\mu(\xi)-\fint_{\mathcal{O}(\gamma_n^{-1})}u_i(\xi)\,d\mu(\xi)\right).
\end{align*}
Observe that for every $n$ there is a geodesic segment $[\gamma_n^{-1}\gamma,\gamma_n^{-1}]$ that contains $1$. Applying Remark \ref{rmkSombras}, since $u_i$ is Lipschitz for every $i=1,\ldots,k$, if $\gamma_n^{-1}\gamma$ and $\gamma_n^{-1}$ are far enough away from $1$, then 
$$\fint_{\mathcal{O}(\gamma_n^{-1}\gamma)}u_i(\xi)\,d\mu(\xi)\text{ and }\fint_{\mathcal{O}(\gamma_n^{-1}\gamma)}u_i(\xi)\,d\mu(\xi)$$
are respectively close to $u_i(\xi_0)$ and $u_i(\eta_0)$ where $\xi_0$ and $\eta_0$ are $C$-diametrically opposed for $C$ depending on the hyperbolicity constant of $\Gamma$. This implies that $\varrho_\phi\bigl(c(\gamma)\bigr)\to+\infty$ when $\ell=d_S(\gamma,1)\to+\infty$; thus, the theorem follows by applying Lemma \ref{lemaDoubling}.

\end{proof}

\begin{remark}
If $\partial\Gamma$ admits a Lipschitz function $u$ satisfying $|u(\xi)-u(\eta)|\geq 1$ for every pair of $C$-diametrically opposed points $\xi$ and $\eta$, then there is a proper cocycle for the right-regular representation $\mathfrak{r}_\phi$. 
\end{remark}

\section{A boundary representation}

Let $\Gamma$ be a non-elementary hyperbolic group equipped with a roughly geodesic $\epsilon$-good left invariant metric $dist$ that is quasi-isometric to the word metric. Denote by $|\gamma|:=dist(\gamma,1)$ the corresponding length function on $\Gamma$. Its boundary $\partial \Gamma$ is equipped with the family of visual metrics $\{d_{\gamma,\epsilon}\}_{\gamma\in\Gamma}$ and the $Q$-conformal density $(\nu_x)_{x\in X}$ for the action of $\Gamma$ on a Cayley graph $X=X_{\Gamma,S}$. We denote $(\cdot|\cdot)=(\cdot|\cdot)_1$ and $d=d_{1,\epsilon}$. Fix a doubling Young function $\phi$ and $\theta$ as in Lemma \ref{lemmaDoub2}. 


Consider on $\partial\Gamma\times\partial\Gamma$ the Bowen-Margulis-Sullivan measure $m=m_{BMS}$ defined by
$$dm(\xi,\eta)=\frac{d\nu_1(\xi) d\nu_1(\eta)}{d^{2Q}(\xi,\eta)},$$
which is invariant under the diagonal action defined by
$$\gamma\cdot(\xi,\eta)=(\gamma^{-1}\xi,\gamma^{-1}\eta),\quad\text{for }\gamma\in\Gamma,\ \xi,\eta\in\partial\Gamma.$$
This is a consequence of \eqref{visualrough} and the equality in \eqref{qsDensity}.

For every  $\gamma \in \Gamma$ and every $f\in L^{\phi}(\partial \Gamma \times \partial \Gamma, m)$ we write 
$$\sigma(\gamma)f(\xi,\eta)=f(\gamma^{-1}\xi,\gamma^{-1}\eta).$$

\begin{proposition} 
The map
$\sigma:\Gamma\to\operatorname{Iso}
(L^\phi(\partial\Gamma\times\partial\Gamma,m))$
defines a linear isometric representation.
Moreover, the Besov-Orlicz space defined in \eqref{Besovspace},
identified with its image under the map $Du(\xi,\eta)=u(\xi)-u(\eta)$,
is a closed invariant subspace. Thus the restriction of
$\sigma$ to this space defines an isometric subrepresentation.
\end{proposition}

\begin{proof}
For every $\alpha>0$,
\begin{align*}
\int_{\partial\Gamma\times\partial\Gamma}
\phi\left(
\frac{\sigma(\gamma)f(\xi,\eta)}{\alpha}
\right)dm(\xi,\eta)
&=
\int_{\partial\Gamma\times\partial\Gamma}
\phi\left(
\frac{f(\gamma^{-1}\xi,\gamma^{-1}\eta)}{\alpha}
\right)dm(\xi,\eta)\\
&=
\int_{\partial\Gamma\times\partial\Gamma}
\phi\left(
\frac{f(\xi,\eta)}{\alpha}
\right)dm(\xi,\eta),
\end{align*}
where the last equality follows from the invariance
of $m$ under the diagonal action of $\Gamma$.
Hence $\|\sigma(\gamma)f\|_\phi=\|f\|_\phi$.
Moreover,
$\sigma(\gamma\gamma')=\sigma(\gamma)\sigma(\gamma')$
and $\sigma(1)=\mathrm{Id}$, so $\sigma$ is an isometric
representation.

The map $[u]\mapsto Du$ is isometric by definition of the
Besov-Orlicz norm. Its image is therefore closed, since
the Besov-Orlicz space is complete.
Finally,
\[
\sigma(\gamma)Du=D(u\circ\gamma^{-1}),
\]
which proves invariance and the last assertion.
\end{proof}

Write for $\gamma\in\Gamma$ and $\xi,\eta\in\partial\Gamma$, 
$$b(\gamma)(\xi,\eta)=\beta_\xi(1,\gamma)-\beta_\eta(1,\gamma),$$
where $\beta_\xi$ denotes the Busemann function centered at $\xi\in \partial \Gamma$.

The following proposition gives a proof of Theorem \ref{main2}:

\begin{proposition}
\label{CocicloPropio}
If $\phi$ satisfies
\begin{equation}\label{decayProp}
 \sum_{k\in\N} \phi(e^{-k})e^{Qk}\men+\infty,   
\end{equation}
then $b$ is well defined from $\Gamma$ to $L^\phi(\partial\Gamma\times\partial\Gamma,m_{BMS})$ and it is a proper cocycle for the representation $\sigma$. 
\end{proposition}

\begin{proof}
The cocycle condition is easy to verify from \eqref{propBusemann1} and \eqref{propBusemann2}:
\begin{align*}
b(\gamma_1\gamma_2)(\xi,\eta) &=\beta_\xi(1,\gamma_1\gamma_2)-\beta_\eta(1,\gamma_1\gamma_2)\\
&=\beta_\xi(1,\gamma_1)+\beta_\xi(\gamma_1,\gamma_1\gamma_2)-\beta_\eta(1,\gamma_1)-\beta_\eta(\gamma_1 ,\gamma_1\gamma_2)\\
&=\bigl(\beta_\xi(1,\gamma_1)-\beta_\eta(1,\gamma_1)\bigr)+\bigl(\beta_{\gamma_1^{-1}\xi}(1,\gamma_2)-\beta_{\gamma_1^{-1}\eta}(1,\gamma_2)\bigr)\\
&=b(\gamma_1)(\xi,\eta)+\sigma(\gamma_1)b(\gamma_2)(\xi,\eta).
\end{align*}

By Lemma 4.2 in \cite{N}, the function $\xi\mapsto e^{Q\beta_\xi(1,\gamma)}$ is Lipschitz. Then, using that it is continuous and positive, and the inequality $|\log a-\log b|\leq |a-b|/m$ for $a,b\geq m>0$, we have that for every $\gamma\in\Gamma$ there exists a constant $L_\gamma>0$ such that $|b(\gamma)(\xi,\eta)|\leq L_\gamma d(\xi,\eta)$. Using the same argument as in Proposition \ref{propBesov} we can see that $\|b(\gamma)\|\men+\infty$ for every $\gamma\in\Gamma$.

Now we have to prove that $\|b(\gamma)\|_{\phi}\to +\infty$ if $\gamma\to\infty$. Since $\phi$ is doubling, this is equivalent to $\varrho_\phi(b(\gamma))\to+\infty$.

Observe that $|b(\gamma)(\xi,\eta)|=2\bigl|(\gamma|\xi)-(\gamma|\eta)\bigr|$, thus
\begin{align*}
\varrho_\phi(b(\gamma)) &= \int_{\partial\Gamma\times\partial\Gamma}\frac{\phi\Bigl(2\bigl|(\gamma|\xi)-(\gamma|\eta)\bigr|\Bigr)}{d(\xi,\eta)^{2Q}}\, d\nu_1(\xi)d\nu_1(\eta)\\
& = \int_{\partial\Gamma\times\partial\Gamma} \phi\Bigl(2\bigl|(\gamma|\xi)-(\gamma|\eta)\bigr|\Bigr)e^{2Q\epsilon(\xi|\eta)}\, d\nu_1(\xi)d\nu_1(\eta)\\
& \succeq \int_{\partial\Gamma\times\partial\Gamma}\phi\Bigl((\gamma|\xi)-(\gamma|\eta)\Bigr)e^{2 Q\epsilon\min\{(\gamma|\xi),(\gamma|\eta)\}}\, d\nu_1(\xi)d\nu_1(\eta).
\end{align*}
We write $f\preceq g$ if there exists a constant $C$ such that $f\leq Cg$. Here, the $\delta$-hyperbolicity gives $(\xi|\eta)\geq \min\{(\gamma|\xi),(\gamma|\eta)\}-\delta$ and the monotonicity of $\phi$.

Observe that, if $\omega\in\partial \Gamma$ is such that $(\gamma|\omega)=M(\gamma):=\max\{(\gamma|\xi) : \xi\in\partial\Gamma\}$, then 
$$B_{1,\epsilon}\left(\omega,e^{- \epsilon(r+\delta)}\right)\subset \{\xi\in\partial\Gamma : (\gamma|\xi)\geq r\}\subset B_{1,\epsilon}\left(\omega,e^{-\epsilon(r-\delta)}\right).$$
Thus, by the Ahlfors-regularity we have
\begin{equation}\label{est}
C^{-1}e^{- Q \epsilon r}\leq \nu_x\Bigl(\bigl\{\xi\in\partial\Gamma : (\gamma|\xi)\geq r\bigr\}\Bigr)\leq C e^{- Q \epsilon r},    
\end{equation}
for some constant $C\geq 1$ and $0\leq r\leq M(\gamma)-\delta$.

Given $c>0$ we define for every $k\in\N$ the set
$$\mathcal{A}_k:=\Bigl\{\xi\in\partial\Gamma : kc\leq (\gamma|\xi)\men(k+1)c\Bigr\}.$$
Observe that \eqref{est} implies
$$\Bigl(C^{-1}-Ce^{- Q\epsilon c}\Bigr)e^{-k(Q\epsilon c)}\leq \nu_1(\mathcal{A}_k)\leq Ce^{-k(Q\epsilon c)},$$
then, if we choose $c$ big enough we obtain $\nu_1(\mathcal{A}_k)\asymp e^{- k(Q\epsilon c)}$ for $0\leq k\leq N(\gamma):=\lfloor (M(\gamma)-\delta)/c \rfloor-1$.

We have,
$$\varrho_\phi(b(\gamma))\succeq \sum_{0\leq j\men k\leq N(\gamma)} \int_{\eta\in \mathcal{A}_j}\int_{\xi\in \mathcal{A}_k} \phi\Bigl((\gamma|\xi)-(\gamma|\eta)\Bigr)e^{2 Q\epsilon\min\{(\gamma|\xi),(\gamma|\eta)\}}\, d\nu_1(\xi)d\nu_1(\eta).$$

If $\xi\in \mathcal{A}_k$ and $\eta\in \mathcal{A}_j$ with $j\men k$, then 
$$\bigl|(\gamma|\xi)-(\gamma,\eta)\bigr|\geq (k-j-1)c\text{ and }\min\bigl\{(\gamma|\xi),(\gamma|\eta)\bigr\}=(\gamma|\eta)\geq jc,$$
thus
\begin{align*}
\varrho_\phi(b(\gamma)) &\succeq \sum_{1\leq j\men k\leq N(\gamma)} \phi\Bigl((k-j-1)c\Bigr)\, e^{2 Q\epsilon jc}\, e^{- Q\epsilon kc}\, e^{- Q\epsilon jc}\\
& \geq \sum_{i=1}^{N(\gamma)-1} \phi(2c)e^{-2Q\epsilon c}= e^{-2Q\epsilon c}\phi(2c)(N(\gamma)-1). 
\end{align*}
In the second line we restrict the sum to the terms with $k=j+1$.

When $|\gamma|\to \infty$, we have $M(\gamma)\to+\infty$ and then $N(\gamma)\to +\infty$. This implies that $b(\gamma)$ is proper.
\end{proof}

\begin{remark}
Observer that, given $\Gamma$, $\sigma$ admits a proper cocycle if $\phi$ satisfies \eqref{decayProp} for $Q$ being the Hausdorff dimension of some visual metric associated to a $\epsilon$-good metric on $\Gamma$ that is quasi-isometric equivalent to the word metric. Thus, the condition required for $\phi$ is stronger than the one required in the proof of Theorem \ref{main}. Indeed, the infimum of such Hausdorff dimensions $Q$ is defined in \cite{Min} as the \textit{hyperbolic dimension} of the group $\Gamma$, which is bigger or equal than the conformal dimension of $\partial\Gamma$.
\end{remark}

\section{Appendix: boundary quasi-representations}

A natural isometric representation of $\Gamma$ on $L^p(\partial\Gamma,\nu_1)$ is given by
\begin{equation}\label{pip}
\pi_p(\gamma)f(\xi)=\left(\frac{d\nu_\gamma}{d\nu_1}(\xi)\right)^{\frac{1}{p}}f\bigl(\gamma^{-1}\xi\bigr),\quad \gamma\in\Gamma,\ \xi\in\partial\Gamma..    
\end{equation}
The power by $1/p$ assures that $\pi_p$ is isometric. A similar (but weaker) condition in the Orlicz case can be obtain by substituting the function $t\mapsto t^{\frac{1}{p}}$ by $\theta^{-1}$. We then define 
$$\pi_{\theta}(\gamma)f(\xi)=\theta^{-1}\left(\frac{d\nu_{\gamma}}{d\nu_1}(\xi)\right)f(\gamma^{-1}\xi),\quad \gamma\in\Gamma,\ \xi\in\partial\Gamma.$$

We find two difficulties in making this generalization: $\pi_\theta$ is not isometric but just uniformly bounded, and it is not a morphism but a quasi-morphism.  

\begin{proposition}
The above formula defines a map $\pi_{\theta}:\Gamma \to \mathbb{B}(L^{\phi}(\partial \Gamma))$ satisfying 
\begin{enumerate}
\item For all $\gamma\in \Gamma$, $\|\pi_{\theta}(\gamma)\|_{op}\leq 1$. 
\item For all $\gamma, \gamma'\in \Gamma$ we have $\|\pi_{\theta}(\gamma \gamma ')-\pi_{\theta}(\gamma)\pi_{\theta}( \gamma ')\|_{op}\leq 1.$
\end{enumerate}
\end{proposition}

\begin{proof}
Observe that 
\begin{align*}
\int_{\partial\Gamma}\phi\left(\frac{\pi_{\theta}(\gamma)f(\xi)}{\alpha}\right)d\nu_1(\xi) &= \int_{\partial\Gamma} \phi\left(\frac{1}{\alpha}\theta^{-1}\left(\frac{d\nu_{\gamma}}{d\nu_1}(\xi)\right)f(\gamma^{-1}\xi) \right)d\nu_1(\xi)\\
&\leq \int_{\partial\Gamma} \phi\left(\frac{f(\gamma^{-1}\xi)}{\alpha} \right)\frac{d\nu_{\gamma}}{d\nu_1}(\xi)d\nu_1(\xi)\\ 
&=\int_{\partial\Gamma} \phi\left(\frac{f(\gamma^{-1}\xi)}{\alpha}\right)d\nu_{1}(\gamma^{-1}\xi).
\end{align*}
This implies $\bigl\|\pi_{\theta}(\gamma)f\bigr\|_{\phi}\leq \|f\|_{\phi}$. Therefore, $\|\pi_\theta(\gamma)\|_{op}\leq 1$ for every $\gamma\in\Gamma$.

For the second assertion, observe that, given $f\in L^\phi(\partial\Gamma)$ and $\xi\in\partial\Gamma$ we have
\begin{align*}
\Bigl|\bigl(\pi_\theta(\gamma\gamma')-\pi_\theta(\gamma)\pi_\theta(\gamma')\bigr)f(\xi)\Bigr| &=  \left|\theta^{-1}\left(
\frac{d\nu_{\gamma\gamma'}}{d\nu_1}(\xi)
\right)
-\theta^{-1}\left(
\frac{d\nu_{\gamma}}{d\nu_1}(\xi)
\right)
\theta^{-1}\left(
\frac{d\nu_{\gamma'}}{d\nu_1}(\gamma^{-1}\xi)
\right)\right|\bigl|f((\gamma\gamma')^{-1}\xi)\bigr|\\
&\leq \max\left\{\theta^{-1}\left(
\frac{d\nu_{\gamma\gamma'}}{d\nu_1}(\xi)
\right)
,\theta^{-1}\left(
\frac{d\nu_{\gamma}}{d\nu_1}(\xi)
\right)
\theta^{-1}\left(
\frac{d\nu_{\gamma'}}{d\nu_1}(\gamma^{-1}\xi)
\right)\right\}\bigl|f((\gamma\gamma')^{-1}\xi)\bigr|.
\end{align*}
Studying separately the two possibilities for the maximum and applying the monotonicity of $\phi$, the relation between $\phi$ and $\theta$ and the Radon-Nikodynm chain rule, we obtain for every $\alpha\may 0$,
$$\phi\left(
\frac{
\left|
\bigl(\pi_\theta(\gamma\gamma')
-\pi_\theta(\gamma)\pi_\theta(\gamma')\bigr)
f(\xi)
\right|}{\alpha}
\right)\leq \phi\left(
\frac{|f((\gamma\gamma')^{-1}\xi)|}{\alpha}
\right)
\frac{d\nu_{\gamma\gamma'}}{d\nu_1}(\xi).$$
Therefore,
\begin{align*}
\varrho_\phi\left(\frac{\bigl(\pi_\theta(\gamma\gamma')
-\pi_\theta(\gamma)\pi_\theta(\gamma')\bigr)
f(\xi)}{\alpha}\right)
&\leq
\int_{\partial\Gamma}
\phi\left(
\frac{|f((\gamma\gamma')^{-1}\xi)|}{\alpha}
\right)
\frac{d\nu_{\gamma\gamma'}}{d\nu_1}(\xi)
\,d\nu_1(\xi)\\
&\quad=
\int_{\partial\Gamma}
\phi\left(
\frac{|f((\gamma\gamma')^{-1}\xi)|}{\alpha}
\right)d\nu_{\gamma\gamma'}(\xi)\\
&\quad=
\int_{\partial\Gamma}
\phi\left(
\frac{|f(\xi)|}{\alpha}
\right)d\nu_1(\xi),
\end{align*}
The last equality follows from the equivariance of the conformal density.

By the definition of the $L^\phi$-norm, we have
\[
\left\|
\bigl(\pi_\theta(\gamma\gamma')
-\pi_\theta(\gamma)\pi_\theta(\gamma')\bigr)f
\right\|_\phi
\leq \|f\|_\phi.
\]
Therefore,
\[
\left\|
\pi_\theta(\gamma\gamma')
-\pi_\theta(\gamma)\pi_\theta(\gamma')
\right\|_{\mathrm{op}}
\leq 1.
\]
This completes the proof.
\end{proof}

Given two quasi-representations $\rho,\tau$ on Banach spaces $V,W$,
we say that they are isomorphic if there exists an intertwiner,
that is, a bounded invertible linear operator $S:V\to W$ such that
$S\rho(\gamma)=\tau(\gamma)S$ for every $\gamma\in\Gamma$.

We denote
\[
\mu=\nu_1\otimes\nu_1,\qquad
E=L^\phi(\partial\Gamma\times\partial\Gamma,\mu),
\qquad
F=L^\phi(\partial\Gamma\times\partial\Gamma,m).
\]

To specify the tensor completion, consider the algebraic tensor product
\[
\mathcal A=
L^\infty(\partial\Gamma,\nu_1)
\otimes L^\infty(\partial\Gamma,\nu_1).
\]
We identify an element $u=\sum_{j=1}^n f_j\otimes g_j$ with the function
\[
u(\xi,\eta)=\sum_{j=1}^n f_j(\xi)g_j(\eta),
\]
and equip $\mathcal A$ with the norm
\[
\|u\|_{\phi,\otimes}
=
\left\|\sum_{j=1}^n f_j(\xi)g_j(\eta)\right\|_E.
\]
Since $\phi$ is doubling and $\nu_1$ is finite, bounded simple functions
are dense in $E$. Approximating measurable sets in product measure by
finite unions of measurable rectangles shows that $\mathcal A$ is dense
in $E$. Thus its completion for this norm is canonically isometric to
$E$:
\[
\overline{\mathcal A}^{\,\|\cdot\|_{\phi,\otimes}}
=
L^\phi(\partial\Gamma\times\partial\Gamma,\mu).
\]
The norm used here is the $L^\phi$-norm for the product measure.
It is not assumed to be a crossnorm: in general,
$\|f\otimes g\|_{\phi,\otimes}=\|f\|_\phi\|g\|_\phi$ need not hold.
In particular, this identification does not assert an identification
with the projective or injective tensor product of the two Banach
spaces $L^\phi(\partial\Gamma,\nu_1)$.

For convenience, we write for the Radon-Nikodym cocycle
\[c:(\gamma,\xi)\in \Gamma \times \partial \Gamma \mapsto c_\gamma(\xi)=\frac{d\nu_\gamma}{d\nu_1}(\xi)\in \mathbb{R}^{+},
\]
satisfying for all $\gamma_{1},\gamma_{2},\xi \in \partial \Gamma,$ the cocycle identity $c_{\gamma_1 \gamma_2}(\xi)=c_{\gamma_1 }(\xi) c_{\gamma_2}(\gamma_1  ^{-1}\xi).$
We define, for every $\gamma\in\Gamma$ and every $f\in E$,
\[
\Pi_\theta(\gamma)f(\xi,\eta)
=
\theta^{-1}(c_{\gamma}(\xi))
\theta^{-1}(c_{\gamma}(\eta))
f(\gamma^{-1}\xi,\gamma^{-1}\eta).
\]
For each fixed $\gamma$, the derivative $c_\gamma$ is essentially
bounded, so $\pi_\theta(\gamma)$
preserves $L^\infty(\partial\Gamma,\nu_1)$. On $\mathcal A$, the above
formula therefore agrees with
$\pi_\theta(\gamma)\otimes\pi_\theta(\gamma)$.
The first assertion below shows that it extends uniquely to a
contraction on the completion $E$.

\begin{proposition}\label{prop:boundary-quasi-intertwiner}
The above formula defines a map
$\Pi_\theta:\Gamma\to\mathbb B(E)$ satisfying the following properties:
\begin{enumerate}
\item For every $\gamma\in\Gamma$,
$\|\Pi_\theta(\gamma)\|_{op}\leq1$.

\item The multiplication operator
\[
T:E\longrightarrow F,\qquad
Tf(\xi,\eta)=
\theta^{-1}\bigl(d^{2Q}(\xi,\eta)\bigr)f(\xi,\eta),
\]
is injective and satisfies $\|T\|_{op}\leq1$. Moreover, for every
$\gamma\in\Gamma$,
\[
\bigl\|T\Pi_\theta(\gamma)-\sigma(\gamma)T\bigr\|_{op}\leq1.
\]

\item If $\Pi_\theta$ and $\sigma$ are isomorphic, then
$\pi_\theta$ is an isometric representation.
\end{enumerate}
Here all operator norms are associated with the corresponding
Luxemburg norms.
\end{proposition}

\begin{proof}
We use the inequality
\begin{equation}\label{eq:boundary-quasi-intertwiner-scaling}
\phi\bigl(\theta^{-1}(a)t\bigr)\leq a\phi(t)
\qquad(a>0,\ t\geq0).
\end{equation}
For the first assertion, observe that, for every $f\in E$ and
every $\alpha>0$,
\begin{align*}
&\int_{\partial\Gamma\times\partial\Gamma}
\phi\left(\frac{|\Pi_\theta(\gamma)f(\xi,\eta)|}{\alpha}\right)
\,d\mu(\xi,\eta)\\
&\quad=
\int_{\partial\Gamma\times\partial\Gamma}
\phi\left(
\theta^{-1}(c_{\gamma}(\xi))\theta^{-1}(c_{\gamma}(\eta))
\frac{|f(\gamma^{-1}\xi,\gamma^{-1}\eta)|}{\alpha}
\right)\,d\mu(\xi,\eta)\\
&\quad\leq
\int_{\partial\Gamma\times\partial\Gamma}
\phi\left(
\frac{|f(\gamma^{-1}\xi,\gamma^{-1}\eta)|}{\alpha}
\right)
c_{\gamma}(\xi)c_{\gamma}(\eta)\,d\mu(\xi,\eta)\\
&\quad=
\int_{\partial\Gamma\times\partial\Gamma}
\phi\left(\frac{|f(\xi,\eta)|}{\alpha}\right)\,d\mu(\xi,\eta),
\end{align*}
where the last equality follows from the equivariance of the measures.
This implies
$\|\Pi_\theta(\gamma)f\|_E\leq\|f\|_E$.
Therefore, $\|\Pi_\theta(\gamma)\|_{op}\leq1$.

For the second assertion, observe that
\begin{align*}
&\int_{\partial\Gamma\times\partial\Gamma}
\phi\left(\frac{|Tf(\xi,\eta)|}{\alpha}\right)\,dm(\xi,\eta)\\
&\quad=
\int_{\partial\Gamma\times\partial\Gamma}
\phi\left(
\theta^{-1}\bigl(d^{2Q}(\xi,\eta)\bigr)
\frac{|f(\xi,\eta)|}{\alpha}
\right)
\frac{d\mu(\xi,\eta)}{d^{2Q}(\xi,\eta)}\\
&\quad\leq
\int_{\partial\Gamma\times\partial\Gamma}
\phi\left(\frac{|f(\xi,\eta)|}{\alpha}\right)\,d\mu(\xi,\eta).
\end{align*}
Hence $\|Tf\|_F\leq\|f\|_E$, and $\|T\|_{op}\leq1$.
Since $\theta^{-1}(d^{2Q}(\xi,\eta))>0$ off the diagonal,
the operator $T$ is injective.

To estimate the intertwining defect, recall that the invariance of $m$
and the identity $dm=d^{-2Q}\,d\mu$ imply
\begin{equation}\label{eq:boundary-quasi-intertwiner-kernel}
d^{2Q}(\gamma^{-1}\xi,\gamma^{-1}\eta)
=
d^{2Q}(\xi,\eta)c_{\gamma}(\xi)c_{\gamma}(\eta)
\end{equation}
for $\mu$-almost every $(\xi,\eta)$. Put
\begin{align*}
a_\gamma(\xi,\eta)
&=
\theta^{-1}\bigl(d^{2Q}(\xi,\eta)\bigr)
\theta^{-1}(c_{\gamma}(\xi))
\theta^{-1}(c_{\gamma}(\eta)),\\
b_\gamma(\xi,\eta)
&=
\theta^{-1}\bigl(
d^{2Q}(\gamma^{-1}\xi,\gamma^{-1}\eta)
\bigr).
\end{align*}
Then, for every $f\in E$,
\[
\bigl(T\Pi_\theta(\gamma)-\sigma(\gamma)T\bigr)f(\xi,\eta)
=
\bigl(a_\gamma(\xi,\eta)-b_\gamma(\xi,\eta)\bigr)
f(\gamma^{-1}\xi,\gamma^{-1}\eta).
\]
By \eqref{eq:boundary-quasi-intertwiner-scaling} and
\eqref{eq:boundary-quasi-intertwiner-kernel}, for every $t\geq0$,
\begin{align*}
\phi\bigl(a_\gamma(\xi,\eta)t\bigr)
&\leq d^{2Q}(\xi,\eta)c_{\gamma}(\xi)c_{\gamma}(\eta)\phi(t),\\
\phi\bigl(b_\gamma(\xi,\eta)t\bigr)
&\leq d^{2Q}(\xi,\eta)c_{\gamma}(\xi)c_{\gamma}(\eta)\phi(t).
\end{align*}
Using the inequality
\[
|a_\gamma(\xi,\eta)-b_\gamma(\xi,\eta)|
\leq
\max\{a_\gamma(\xi,\eta),b_\gamma(\xi,\eta)\},
\]
and the monotonicity of $\phi$, we obtain
\[
\phi\bigl(
|a_\gamma(\xi,\eta)-b_\gamma(\xi,\eta)|t
\bigr)
\leq d^{2Q}(\xi,\eta)c_{\gamma}(\xi)c_{\gamma}(\eta)\phi(t).
\]
Consequently, for every $f\in E$ and every $\alpha>0$,
\begin{align*}
&\int_{\partial\Gamma\times\partial\Gamma}
\phi\left(
\frac{
\left|
\bigl(T\Pi_\theta(\gamma)-\sigma(\gamma)T\bigr)f(\xi,\eta)
\right|}{\alpha}
\right)\,dm(\xi,\eta)\\
&\quad\leq
\int_{\partial\Gamma\times\partial\Gamma}
\phi\left(
\frac{|f(\gamma^{-1}\xi,\gamma^{-1}\eta)|}{\alpha}
\right)
c_{\gamma}(\xi)c_{\gamma}(\eta)\,d\mu(\xi,\eta)\\
&\quad=
\int_{\partial\Gamma\times\partial\Gamma}
\phi\left(\frac{|f(\xi,\eta)|}{\alpha}\right)\,d\mu(\xi,\eta).
\end{align*}
By the definition of the $L^\phi$-norms, this gives
\[
\left\|
\bigl(T\Pi_\theta(\gamma)-\sigma(\gamma)T\bigr)f
\right\|_F
\leq\|f\|_E.
\]
Therefore,
\[
\bigl\|T\Pi_\theta(\gamma)-\sigma(\gamma)T\bigr\|_{op}\leq1.
\]

For the last assertion, suppose that there exists a bounded
invertible linear operator $S:E\to F$ satisfying
\[
S\Pi_\theta(\gamma)=\sigma(\gamma)S
\qquad\text{for every }\gamma\in\Gamma.
\]
Since $\sigma$ is a representation, we have
\[
\Pi_\theta(\gamma\gamma')
=
\Pi_\theta(\gamma)\Pi_\theta(\gamma')
\qquad\text{and}\qquad
\Pi_\theta(1)=\mathrm{Id}.
\]

Since $\nu_1$ is finite, the constant function $1$ belongs to $E$.
Applying $\Pi_\theta(1)=\mathrm{Id}$ to this function gives
\[
\bigl(\theta^{-1}(1)\bigr)^2=1.
\]
As $\theta^{-1}(1)>0$, it follows that
$\theta^{-1}(1)=1$, and hence $\pi_\theta(1)=\mathrm{Id}$.

Now fix $\gamma,\gamma'\in\Gamma$ and define
\[
r_{\gamma,\gamma'}(\xi)
=
\frac{\theta^{-1}(c_{\gamma\gamma'}(\xi))}
{\theta^{-1}(c_\gamma(\xi))
 \theta^{-1}(c_{\gamma'}(\gamma^{-1}\xi))}.
\]
This function is well defined and positive for
$\nu_1$-almost every $\xi$.

Applying the equality
$\Pi_\theta(\gamma\gamma')
=\Pi_\theta(\gamma)\Pi_\theta(\gamma')$
to the constant function $1$, we obtain
\[
r_{\gamma,\gamma'}(\xi)\,
r_{\gamma,\gamma'}(\eta)=1
\]
for $\mu$-almost every $(\xi,\eta)$, where
$\mu=\nu_1\otimes\nu_1$.

By Fubini's theorem, there exists $\xi_0$ such that
\[
r_{\gamma,\gamma'}(\xi_0)\,
r_{\gamma,\gamma'}(\eta)=1
\]
for $\nu_1$-almost every $\eta$. Therefore
$r_{\gamma,\gamma'}$ is almost everywhere equal to a positive
constant. The preceding equality implies that this constant
is $1$. Thus
\[
\theta^{-1}(c_{\gamma\gamma'}(\xi))
=
\theta^{-1}(c_\gamma(\xi))
\theta^{-1}(c_{\gamma'}(\gamma^{-1}\xi))
\]
for $\nu_1$-almost every $\xi$. It follows that
\[
\pi_\theta(\gamma\gamma')
=
\pi_\theta(\gamma)\pi_\theta(\gamma').
\]
Hence $\pi_\theta$ is a representation.

Finally, since $\|\pi_\theta(\gamma)\|_{op}\leq1$ for every
$\gamma\in\Gamma$, we have, for every
$f\in L^\phi(\partial\Gamma)$,
\[
\|f\|_\phi
=
\|\pi_\theta(\gamma^{-1})\pi_\theta(\gamma)f\|_\phi
\leq
\|\pi_\theta(\gamma)f\|_\phi
\leq
\|f\|_\phi.
\]
Therefore each $\pi_\theta(\gamma)$ is a surjective linear
isometry, and $\pi_\theta$ is an isometric representation.
This completes the proof.
\end{proof}

In particular, if $\pi_\theta$ has a nonzero multiplicative defect,
then $\Pi_\theta$ and $\sigma$ are not isomorphic.\\

\begin{remark}
In the $L^p$-setting, Proposition~\ref{prop:boundary-quasi-intertwiner}
takes a particularly simple form. Indeed, choosing $\theta(t)=t^p$,
we recover the isometric boundary representation $\pi_p$ defined
in \eqref{pip} and its tensor square $\Pi_p=\pi_p\otimes\pi_p$
on $L^p(\partial\Gamma\times\partial\Gamma,\mu)$.
Moreover, the isometric isomorphism
\[
T_p:L^p(\mu)\longrightarrow L^p(m),\qquad
T_pf(\xi,\eta)=d(\xi,\eta)^{2Q/p}f(\xi,\eta),
\]
intertwines $\pi_p\otimes\pi_p$ with the representation $\sigma$
induced by the diagonal action of $\Gamma$ on the space of geodesics
equipped with the Bowen--Margulis--Sullivan measure and makes $(\pi_{p}\otimes \pi_{p},L^p(\partial\Gamma\times\partial\Gamma,\mu))$ and $(\sigma,L^p(\partial\Gamma\times\partial\Gamma,m))$ are isomorphic.
\end{remark}

\end{document}